\documentclass[twoside,12pt,a4paper]{article}
\usepackage[T1]{fontenc}
\usepackage{lmodern}
\usepackage{amsmath,amssymb,amsthm,mathtools,mathrsfs}
\usepackage{microtype}
\usepackage[top=2cm,bottom=2.5cm,left=2.5cm,right=2.5cm]{geometry}
\usepackage[hidelinks]{hyperref}

\hypersetup{
  pdftitle={Nonnegative quadratic moment coefficients for zonoids},
  pdfauthor={Yaping Mao},
  pdfsubject={Quadratic moment coefficients and weighted surface area under zonoid addition},
  pdfkeywords={zonoid, moment matrix, Minkowski addition, weighted surface area, Gale transform}
}

\newtheorem{theorem}{Theorem}[section]
\newtheorem{lemma}[theorem]{Lemma}
\newtheorem{proposition}[theorem]{Proposition}
\newtheorem{corollary}[theorem]{Corollary}
\theoremstyle{definition}
\newtheorem{problem}{Problem}
\theoremstyle{remark}
\newtheorem{remark}[theorem]{Remark}
\numberwithin{equation}{section}

\newcommand{\R}{\mathbb R}
\newcommand{\HH}{\mathcal H}
\newcommand{\N}{\mathbb N}
\newcommand{\M}{\mathcal M}

\newcommand{\tr}{\operatorname{tr}}
\newcommand{\sgn}{\operatorname{sgn}}
\newcommand{\vol}{\operatorname{vol}}
\newcommand{\Id}{I}
\newcommand{\coeff}[2]{[#1]\,#2}
\newcommand{\ip}[2]{\langle #1,#2\rangle}

\title{\textbf{Nonnegative quadratic moment coefficients for zonoids}%
\thanks{Supported by the National Natural Science Foundation of China
(Nos.~12471329 and~12061059).}}
\author{Yaping Mao\thanks{Academy of Plateau Science and Sustainability,
and School of Mathematics and Statistics, Qinghai Normal University,
Xining, Qinghai 810008, China.
\texttt{yapingmao@outlook.com; myp@qhnu.edu.cn}}, \ \ 
Jianbing Liu\thanks{School of Mathematics and Statistics, Beijing Jiaotong University, Beijing 100044, China.
\texttt{jbliu1@bjtu.edu.cn}}}
\date{}

\begin{document}
\maketitle
\begin{abstract}
An origin-symmetric zonoid is a Hausdorff limit of finite Minkowski sums
of centered segments. Alesker [\emph{Ann. of Math.} (2) \textbf{149}
(1999), 977--1005, Question~4] asked whether the polynomial
$\int_{\sum_i\lambda_i K_i}|x|^2\,dx$ has nonnegative coefficients
whenever the $K_i$ are origin-symmetric zonoids and $\lambda_i\geq 0$.
We prove that, in every dimension and for every finite family of such
zonoids, the polynomial $\int_{\sum_i\lambda_i K_i}Q(x)\,dx$ has
nonnegative coefficients for every positive semidefinite quadratic
form $Q$. Taking $Q(x)=|x|^2$ answers the quadratic zonoid case of
Alesker's question.

As a consequence, we answer Malicet's question on first variations for
positive semidefinite quadratic densities when the base and test bodies
are origin-symmetric zonoids and the added summand is any zonoid.
The question is recorded by Fradelizi et al.\ [\emph{J. Anal. Math.}
\textbf{159} (2026), no.~2, 465--511, \S~3.2, before Proposition~3.15].
We also answer Question~5.3 of the same paper by proving that, in every
dimension $n\geq 2$, adding a zonoid containing the origin to a convex
body does not decrease its $|x|^2$-weighted surface area.
\\[2mm]
\\[2mm]
\end{abstract}

\section{Introduction}\label{sec:intro}

We work in Euclidean space \(\R^n\). A compact convex set is a closed,
bounded set that contains the line segment joining any two of its
points. For sets \(K,L\subset\R^n\) and a scalar \(t\geq0\), their
\emph{Minkowski sum} and the \emph{dilation} of \(K\) by \(t\) are
\[
  K+L=\{x+y:x\in K,\ y\in L\},
  \qquad tK=\{tx:x\in K\}.
\]
Given nonempty compact convex sets \(K_1,\ldots,K_s\) and nonnegative
scalars \(\lambda_1,\ldots,\lambda_s\), write
\(\lambda=(\lambda_1,\ldots,\lambda_s)\) and set
\(K(\lambda)=\lambda_1K_1+\cdots+\lambda_sK_s\).

Let \(dx\) denote \(n\)-dimensional Lebesgue measure, so that
\(\vol_n(K)=\int_K 1\,dx\) is the ordinary volume of \(K\).
Minkowski's theorem states that \(\vol_n(K(\lambda))\) is a
homogeneous polynomial of degree \(n\) in \(\lambda_1,\ldots,\lambda_s\).
This means that every monomial that occurs has the form
\(\lambda_1^{a_1}\cdots\lambda_s^{a_s}\), where the exponents are
nonnegative integers satisfying
\(a_1+\cdots+a_s=n\). Each coefficient is nonnegative. Dividing it
by \(n!/(a_1!\cdots a_s!)\) gives the \emph{mixed volume} of the
list consisting of \(a_i\) copies of each \(K_i\)
\cite[Chapter~5]{Schneider}.

Replacing the constant weight \(1\) by a polynomial
\(F:\R^n\to\R\) gives the weighted integral
\(\int_{K(\lambda)}F(x)\,dx\). If \(F\) has degree \(d\), this integral
is a polynomial in \(\lambda_1,\ldots,\lambda_s\) of total degree at
most \(n+d\)~\cite[Corollary~2]{AleskerIntegrals}. For polytopes
(convex hulls of finitely many points), this result goes back to
Pukhlikov and Khovanskii~\cite{PukhlikovKhovanskii}. If \(F\geq0\),
the integral is nonnegative for every \(\lambda\in[0,\infty)^s\).
Its coefficients can still be negative. For the intervals
\(K_1=[1,3]\) and \(K_2=[-3,-1]\), one has
\[
  \int_{\lambda_1K_1+\lambda_2K_2}x^2\,dx
    =\frac{(3\lambda_1-\lambda_2)^3-(\lambda_1-3\lambda_2)^3}{3}.
\]
These intervals have different centers, and the coefficient of
\(\lambda_1^2\lambda_2\) is \(-6\).

A compact convex set \(K\) is \emph{origin-symmetric} if \(K=-K\).
A \emph{centered zonotope} is a finite Minkowski sum of segments
\([-u,u]=\{tu:-1\leq t\leq1\}\). An \emph{origin-symmetric zonoid}
is a Hausdorff limit of centered zonotopes. A general zonoid is a
translate of an origin-symmetric one. We allow lower-dimensional
zonoids and reserve the term \emph{convex body} for a compact convex
set with nonempty interior. We write \(d_H\) for the Hausdorff
distance. On compact convex sets it is the uniform distance between
their support functions \(h_K(u)=\sup_{x\in K}\langle x,u\rangle\)
on the unit sphere.

For the radial weights \(x\mapsto |x|^{2q}\), with \(q\) a positive
integer, Alesker asked which families of origin-symmetric summands
give nonnegative coefficients. He singled out the quadratic case
for zonoids.

\begin{problem}[{Alesker~\cite[Question~4, p.~1004]{Alesker}}]
\label{prob:alesker}
If \(K_1,\ldots,K_s\subset\R^n\) are origin-symmetric zonoids, does
the polynomial \(\int_{K(\lambda)} |x|^2\,dx\) have nonnegative
coefficients?
\end{problem}

Alesker~\cite[Theorem~6.2]{Alesker} proved the planar case, where
every origin-symmetric compact convex set is a zonoid. Our main
theorem concerns the second-moment matrix in arbitrary dimension.
Its trace is the scalar moment in Problem~\ref{prob:alesker}.

\begin{theorem}\label{thm:main}
Let \(n,s\geq1\), and let \(K_1,\ldots,K_s\subset\R^n\) be
origin-symmetric zonoids. For
\(K(\lambda)=\lambda_1K_1+\cdots+\lambda_sK_s\), the unnormalized
second-moment matrix has the expansion
\begin{equation}\label{eq:main}
  \M(K(\lambda))
    =\sum_{|\alpha|=n+2} M_\alpha\lambda^\alpha,
  \qquad \lambda\in[0,\infty)^s,
\end{equation}
where every coefficient matrix \(M_\alpha\) is positive semidefinite.
\end{theorem}

For a nonempty compact convex set \(K\subset\R^n\), the
\emph{unnormalized second-moment matrix} is
\begin{equation}\label{eq:moment}
  \M(K)=\int_K xx^T\,dx ,
\end{equation}
where \(x\) is a column vector and \(T\) denotes transpose. Its
\((i,j)\)-entry is \(\int_K x_i x_j\,dx\), and for each unit vector
\(\xi\), the quantity \(\xi^T\M(K)\xi=\int_K\langle x,\xi\rangle^2\,dx\)
is the second moment in the direction \(\xi\). Since \(dx\) denotes
\(n\)-dimensional Lebesgue measure, \(\M(K)=0\) when \(K\) is lower
dimensional.

Up to normalization, \(\M(K)\) is the second-order volume tensor
\cite{HugSchneiderSchuster,HugSchneider}. For integral representations
of mixed moment tensors, see Przes{\l}awski~\cite{Przeslawski}.

In \eqref{eq:main}, \(\alpha=(\alpha_1,\ldots,\alpha_s)\) has
entries in \(\N_0=\{0,1,2,\ldots\}\), \(|\alpha|=\sum_{i=1}^s\alpha_i\), and
\(\lambda^\alpha=\prod_{i=1}^s\lambda_i^{\alpha_i}\). We write
\([\lambda^\alpha]P\) for the coefficient of \(\lambda^\alpha\) in
\(P\), taken entrywise when \(P\) is a matrix polynomial. For a real
symmetric matrix \(A\), we write \(A\succeq0\) if
\(\xi^TA\xi\geq0\) for every \(\xi\in\R^n\).

\begin{corollary}\label{cor:quadratic}
Let \(K_1,\ldots,K_s\subset\R^n\) be origin-symmetric zonoids.
For every positive semidefinite quadratic form \(Q\), the polynomial
\begin{equation}\label{eq:quadratic}
  \int_{K(\lambda)} Q(x)\,dx
\end{equation}
has nonnegative coefficients. Taking \(Q(x)=|x|^2\) answers
Problem~\ref{prob:alesker} affirmatively in every dimension.
\end{corollary}

\begin{proof}
Write \(Q(x)=x^TAx\) with \(A\succeq0\). Since
\(\int_{K(\lambda)}Q(x)\,dx=\tr(A\M(K(\lambda)))\), the coefficient
of \(\lambda^\alpha\) in \eqref{eq:quadratic} is \(\tr(AM_\alpha)\).
Let \(v_1,\ldots,v_n\) be an orthonormal eigenbasis of \(A\), with
corresponding eigenvalues \(a_1,\ldots,a_n\geq0\). Then
\[
  \tr(AM_\alpha)=\sum_{j=1}^n a_j\,v_j^TM_\alpha v_j\geq0,
\]
since \(M_\alpha\succeq0\) by Theorem~\ref{thm:main}.
\end{proof}

The coefficient of \(t\) in the polynomial
\(\int_{A+tB}Q(x)\,dx\) is the first variation of the weighted volume.
For a locally finite Borel measure \(\mu\) on \(\R^n\) and nonempty
compact convex sets \(A,B\subset\R^n\), the first variation of
\(\mu\) at \(A\) in the direction \(B\) is
\[
  \mu(A;B)=\lim_{t\downarrow0}
  \frac{\mu(A+tB)-\mu(A)}{t},
\]
whenever the limit exists.

Let \(\nu\) be the planar measure with density \(|x|^2\), so that
\(\nu(E)=\int_E |x|^2\,dx\). Fradelizi, Langharst, Madiman, and
Zvavitch~\cite[Theorem~3.13]{FLMZ} proved the comparison below when
the test body \(B\) is the Euclidean unit disk.

\begin{problem}[{Malicet, recorded in
  \cite[\S~3.2, before Proposition~3.15]{FLMZ}}]\label{prob:malicet}
Let \(A\subset\R^2\) be a convex body, and let \(C\subset\R^2\) be
a compact convex set that contains the origin and is symmetric about
some point. Does
\[
  \nu(A+C;B)\geq \nu(A;B)
\]
hold for every origin-symmetric convex body \(B\subset\R^2\)?
\end{problem}

Fradelizi et al.~\cite[Theorem~3.16]{FLMZ} gave a negative answer in
general. They showed that if a Radon measure \(\mu\) on \(\R^n\)
satisfies \(\mu(A+C;B)\geq\mu(A;B)\) for every zonoid \(A\), every
origin-symmetric zonoid \(B\), and every zonoid \(C\) containing the
origin, then \(\mu\) is a constant multiple of Lebesgue measure.

When the base zonoid \(A\) is origin-symmetric,
Corollary~\ref{cor:quadratic} gives a positive result for quadratic
densities in every dimension.

\begin{corollary}\label{cor:malicet}
Let \(Q\) be a positive semidefinite quadratic form on \(\R^n\), and
write \(\mu_Q(E)=\int_E Q(x)\,dx\). If \(A\) and \(B\) are
origin-symmetric zonoids in \(\R^n\) and \(C\) is any zonoid in
\(\R^n\), then
\[
  \mu_Q(A+C;B)\geq\mu_Q(A;B).
\]
\end{corollary}

\begin{proof}
Write \(C=a+Z\), where \(Z\) is an origin-symmetric zonoid. For
\(s,t\geq0\), set \(D_{s,t}=A+sZ+tB\) and
\(p(s,t)=\mu_Q(A+sC+tB)\). Since \(D_{s,t}=-D_{s,t}\), the term
in \(Q(x+sa)\) that is linear in \(x\) integrates to zero over
\(D_{s,t}\). Thus
\[
  p(s,t)=\mu_Q(D_{s,t})+s^2Q(a)\vol_n(D_{s,t}).
\]
By Corollary~\ref{cor:quadratic} and Minkowski's volume theorem,
respectively, \(\mu_Q(D_{s,t})\) and \(\vol_n(D_{s,t})\) are
polynomials in \(s,t\) with nonnegative coefficients. Since
\(Q(a)\geq0\), the same holds for \(p\). The definition of first
variation now gives
\[
  \mu_Q(A+C;B)-\mu_Q(A;B)
    =[t]\bigl(p(1,t)-p(0,t)\bigr)
    =\sum_{i\geq1}[s^it]p(s,t)\geq0 .
\]
\end{proof}

Every centrally symmetric compact convex set in the plane is a
zonoid. Thus, for \(Q(x)=|x|^2\), the only additional hypothesis
that Corollary~\ref{cor:malicet} imposes in
Problem~\ref{prob:malicet} is that the base body \(A\) be
origin-symmetric. It covers every test body \(B\) in Malicet's
question and allows \(C\) to be translated arbitrarily.

When the test body is the Euclidean unit ball \(B^n\) and
\(Q(x)=|x|^2\), the first variation gives the
\emph{quadratically weighted surface area} of a convex body \(K\)
by the formula~\cite{FLMZ}
\[
  P_2(K):=\int_{\partial K}|x|^2\,d\HH^{n-1}(x)=\mu_Q(K;B^n),
\]
where \(\HH^k\) denotes \(k\)-dimensional Hausdorff measure.
Since \(B^n\) is an origin-symmetric zonoid,
Corollary~\ref{cor:malicet} gives \(P_2(K+L)\geq P_2(K)\) when
\(K\) is an origin-symmetric zonoid with nonempty interior and
\(L\) is any zonoid.

When \(0\in K\), the comparison for \(0\in L\) also follows from
monotonicity of \(P_2\) under inclusion of bodies containing the
origin~\cite{AleskerErratum,FLMZ}. In the notation
\(F_{q,K}(r)=\int_{K+rB^n}|x|^{2q}\,dx\), with \(q\in\N_0\) and
\(r\geq0\), this is monotonicity of the coefficient
\(P_2(K)=[r]F_{1,K}(r)\). For Milman's related question about all
coefficients of \(F_{q,K}\) and subsequent results, see
\cite[Question~3, p.~1004]{Alesker}, \cite{Keady}, and
\cite{ZhongKalaj}.

In the plane, Fradelizi et al.~\cite[Theorem~3.13]{FLMZ} proved
\(P_2(K+L)\geq P_2(K)\) for every convex body \(K\), in any position,
and every zonoid \(L\) containing the origin. They formulated the
higher-dimensional problem as a boundary integral inequality for
convex functions.

\begin{problem}[{Fradelizi et al.~\cite[Appendix~B, Question~5.3]{FLMZ}}]
\label{prob:flmz}
Let \(n\geq3\), put \(d=n-1\), and let \(h:\R^d\to[0,\infty)\) be
convex. Does every compact convex set
\(D\subseteq\operatorname{supp}h\) satisfy
\begin{equation}\label{eq:flmz-question}
  \int_{\partial D}\bigl(|y|^2+h(y)^2\bigr)\,d\HH^{d-1}(y)
  \ \geq\ \frac{2}{d}\int_D h(y)\sqrt{1+|\nabla h(y)|^2}\,dy \,?
\end{equation}
\end{problem}

Here \(\operatorname{supp}h\) is the closure of
\(\{y\in\R^d:h(y)>0\}\). We prove that \eqref{eq:flmz-question}
holds with \(2/d\) replaced by \(2\) for every \(d\geq1\) and every
compact convex set \(D\subset\R^d\)
(Proposition~\ref{prop:boundary}). For each fixed \(d\), the constant
\(2\) is optimal even when \(D\subseteq\operatorname{supp}h\).
The sharp boundary inequality therefore answers Problem~\ref{prob:flmz}
and yields the following extension of the planar surface-area comparison.

\begin{theorem}\label{thm:surface}
Let \(n\geq2\). For every convex body \(K\subset\R^n\) and every
zonoid \(L\subset\R^n\) containing the origin,
\[
  P_2(K+L)\geq P_2(K).
\]
\end{theorem}

The rest of the paper is organized as follows.
Section~\ref{sec:tiling} gives a decomposition of zonotopes into
parallelotopes and establishes the polynomiality of \(\M(K(\lambda))\)
for origin-symmetric zonoids. Section~\ref{sec:gale} derives a formula
for the fully mixed coefficient of \(n+2\) centered segments and
proves Theorem~\ref{thm:main}. Section~\ref{sec:surface} proves the
sharp boundary inequality in Proposition~\ref{prop:boundary} and
applies it to obtain the weighted surface-area comparison in
Theorem~\ref{thm:surface}.

\section{Polynomiality and a parallelotope decomposition}\label{sec:tiling}

We first record the continuity facts used to remove genericity
assumptions and pass from zonotopes to zonoids. A matrix
polynomial has polynomial entries; convergence of its
coefficients means convergence of every entry of each
coefficient matrix, for each fixed monomial.

\begin{samepage}
\begin{lemma}\label{lem:continuity}
The following statements hold.
\begin{enumerate}
\item If $K_j\to K$ in the Hausdorff metric, where all sets are nonempty
compact convex subsets of $\R^n$, then $\M(K_j)\to\M(K)$ entrywise.
\item Let $N\in\N_0$, and let $p_j$ be polynomials in $s$ variables with values in a
fixed finite-dimensional vector space and total degree at most $N$.
If $p_j(\lambda)$ converges for every $\lambda\in[0,\infty)^s$,
then the limiting function is a polynomial of total degree at most
$N$, and all coefficients converge. Homogeneity of degree $N$
is preserved.
\end{enumerate}
\end{lemma}
\end{samepage}

\begin{proof}
For the first assertion, all sets lie in a fixed ball.
The indicator $\mathbf1_K$ is one on $K$ and zero outside $K$.
If $x$ is in the interior of $K$, choose $\varepsilon>0$
such that $x+\varepsilon B^n\subset K$. Then
$h_K(u)\ge\ip{x}{u}+\varepsilon$ for every unit vector $u$.
Uniform convergence of the support functions gives
$h_{K_j}(u)\ge\ip{x}{u}+\varepsilon/2$ for all such $u$
and all sufficiently large $j$. Since $K_j$ is the intersection
of its supporting halfspaces, $x\in K_j$.
If $x\notin K$, its distance from the compact set $K$
is positive, and $d_H(K_j,K)\to0$ implies $x\notin K_j$
eventually. Thus $\mathbf1_{K_j}\to\mathbf1_K$ away
from $\partial K$ when $K$ is full dimensional.
To see that its boundary has measure zero, translate an
interior point to the origin. For $0<\delta<1$,
$(1-\delta)K\subset\operatorname{int}K$, so
\[
 \vol_n(\partial K)
 \le\bigl(1-(1-\delta)^n\bigr)\vol_n(K)\longrightarrow0
       \qquad(\delta\downarrow0).
\]
If $K$ is lower dimensional, $K$ itself has measure zero,
and convergence outside $K$ is enough. The entries
$x_ax_b\mathbf1_{K_j}(x)$ are bounded by a common integrable
function supported on the fixed ball. Dominated convergence
proves the assertion entrywise.

For the second assertion, use the grid
$A=\{1,\ldots,N+1\}^s$ and the univariate interpolation
polynomials
\[
 \ell_a(t)=\prod_{\substack{1\le b\le N+1\\b\ne a}}
                 \frac{t-b}{a-b}
       \qquad(1\le a\le N+1).
\]
Each $p_j$ has degree at most $N$ in each variable.
The univariate interpolation formula, applied to one variable
at a time, gives
\[
 p_j(\lambda)=\sum_{(a_1,\ldots,a_s)\in A}
       p_j(a_1,\ldots,a_s)\prod_{r=1}^s\ell_{a_r}(\lambda_r).
\]
Thus every coefficient is a fixed linear combination of these finitely
many values and has a limit. Let $p$ have these limiting
coefficients. At any fixed parameter, the finite coefficient
expansion gives $p_j(\lambda)\to p(\lambda)$, so $p$ agrees
with the prescribed pointwise limit. Coefficients of total
degree greater than $N$ are zero throughout. If the $p_j$
are homogeneous of degree $N$, the same argument applies to
every coefficient of degree different from $N$.
\end{proof}

Let $m\ge n$ be an integer and let
$U=[u_1\ \cdots\ u_m]\in\R^{n\times m}$
have all its $n$-column minors nonzero. We write
$[m]=\{1,\ldots,m\}$ and $|I|$ for the number of elements of
an index set $I$. If $I\subset[m]$ has $n$ elements,
$U_I$ is the square matrix formed by those columns in
increasing index order; its determinant is the corresponding
column minor. For $w\in\R^m$, the vector $w_I$ consists
of the coordinates with indices in $I$, in the same order.
The nonzero-minor assumption says that each such column
family is linearly independent.

Choose $w\in\R^m$ such that,
for every $I\subset[m]$ with $|I|=n$, the equations
\begin{equation}\label{eq:residual}
 U_I^Ty_I=w_I,\qquad r_{Ij}=w_j-\ip{y_I}{u_j}
\end{equation}
satisfy $r_{Ij}\ne0$ for all $j\notin I$.
Such $w$ exists: each forbidden equation is a proper hyperplane
in the height variables, since its coefficient of $w_j$ is one.
For $m=n$ this condition is vacuous.
We call $w$ a height vector: its coordinate $w_i$ is the
last coordinate of the lifted generator $(u_i,w_i)\in\R^{n+1}$.
The numbers $r_{Ij}$ are residual heights after subtracting
the linear functional $x\mapsto y_I^Tx$ on the base space.
For a nonzero real number $a$, $\sgn(a)=a/|a|\in\{-1,1\}$;
we also set $\sgn(0)=0$.

\begin{lemma}\label{lem:tiling}
For $t_1,\ldots,t_m>0$, put
\[
 Z(t)=\sum_{i=1}^m[-t_iu_i,t_iu_i],\qquad
 c_I(t)=\sum_{j\notin I}\sgn(r_{Ij})t_ju_j,
\]
and
\begin{equation}\label{eq:tile}
 T_I(t)=c_I(t)+\sum_{i\in I}[-t_iu_i,t_iu_i].
\end{equation}
The sets $T_I(t)$ have pairwise disjoint interiors and cover $Z(t)$
up to a set of $n$-dimensional measure zero.
\end{lemma}

\begin{proof}
Fix $x\in Z(t)$ and consider the linear program
\begin{equation}\label{eq:lp}
 \max\{w^Tz:Uz=x,\ -t_i\le z_i\le t_i\}.
\end{equation}
The feasible set is the fiber of the linear map $U$ over
$x$, restricted to the coordinate box. It is a compact
polytope. A coordinate is saturated when $|z_i|=t_i$ and
is non-saturated when $|z_i|<t_i$.
For any feasible $z$, \eqref{eq:residual} gives
\begin{equation}\label{eq:dualbound}
 w^Tz=y_I^Tx+\sum_{j\notin I}r_{Ij}z_j
   \le y_I^Tx+\sum_{j\notin I}|r_{Ij}|t_j.
\end{equation}
If $x\in T_I(t)$, its representation in \eqref{eq:tile} achieves
equality. Every optimal point must therefore have
$z_j=\sgn(r_{Ij})t_j$ for $j\notin I$.
The remaining coordinates are uniquely determined by the invertible
matrix $U_I$. Thus this representation is the unique maximizer.
If $x$ belonged to the interiors of two distinct tiles, the
non-saturated coordinate set of this unique maximizer would be
two distinct sets $I$, a contradiction.

To prove coverage, let $C(t)=\prod_i[-t_i,t_i]$ and let $E(t)$ be the
union of $U(F)$ over all faces $F$ of $C(t)$ that fix at least
$m-n+1$ coordinates. Each such face has dimension at most $n-1$,
so $E(t)$ has $n$-dimensional measure zero.
For $x\in Z(t)\setminus E(t)$, every feasible point in
\eqref{eq:lp} has at most $m-n$ saturated coordinates.
The objective attains its maximum because the feasible set
is nonempty and compact. Among its maximizers, choose $z$
with as many saturated coordinates as possible. Suppose
that more than $n$ coordinates remain non-saturated.
The corresponding columns of $U$ are linearly dependent,
so there is a nonzero vector $d$ supported on those coordinates
with $Ud=0$. Both $z+\eta d$ and $z-\eta d$ are feasible
for sufficiently small $\eta>0$. Optimality forces $w^Td=0$.
We may therefore move from $z$ along $d$ until a further
coordinate first reaches an endpoint. The existing saturated
coordinates stay fixed and the objective stays maximal,
contrary to the choice of $z$.

It follows that $z$ has exactly $m-n$ saturated coordinates,
and its $n$ non-saturated coordinates form a set $I$.
For a saturated coordinate $j\notin I$, perturb $z_j$ towards the
interior of its interval and set
$\delta z_I=-U_I^{-1}u_j\,\delta z_j$.
This perturbation is feasible when sufficiently small, and the
change of objective is $r_{Ij}\delta z_j$.
Optimality and $r_{Ij}\ne0$ force
$z_j=\sgn(r_{Ij})t_j$. Hence $x\in T_I(t)$.
The boundaries of the finitely many tiles also have measure zero.
\end{proof}

\begin{lemma}\label{lem:tilemoment}
In the setting of Lemma~\ref{lem:tiling},
\begin{equation}\label{eq:tilemoment}
 \M(T_I(t))=
 2^n|\det U_I|\prod_{i\in I}t_i
 \left(c_I(t)c_I(t)^T+
       \frac13\sum_{i\in I}t_i^2u_iu_i^T\right).
\end{equation}
Consequently, $\M(Z(t))$ is a homogeneous matrix polynomial of
degree $n+2$.
\end{lemma}

\begin{proof}
Let $B_I=\prod_{i\in I}[-t_i,t_i]$, with coordinate vector
$z=(z_i)_{i\in I}$. The map
$z\mapsto c_I(t)+\sum_{i\in I}z_iu_i$ has Jacobian
$|\det U_I|$. Direct integration gives
\[
 \int_{-t_i}^{t_i}z_i\,dz_i=0,\qquad
 \int_{-t_i}^{t_i}z_i^2\,dz_i=\frac{2t_i^3}{3}.
\]
Fubini's theorem yields
\[
 \int_{B_I}z_i\,dz=0,\qquad
 \int_{B_I}z_iz_j\,dz=0\ (i\ne j),\qquad
 \int_{B_I}z_i^2\,dz=
       \frac{2^n}{3}t_i^2\prod_{\ell\in I}t_\ell.
\]
The box has volume $2^n\prod_{i\in I}t_i$. The expansion
of $xx^T$ now gives \eqref{eq:tilemoment}, including the
center term. Sum over the tiles and use
Lemma~\ref{lem:tiling}. Every term has total degree $n+2$.
The identity extends to zero parameters by continuity.
\end{proof}

\begin{proposition}\label{prop:polynomiality}
For any finite family of origin-symmetric zonoids
$K_1,\ldots,K_s\subset\R^n$, the left-hand side of
\eqref{eq:main} is a homogeneous matrix polynomial of degree
$n+2$, or is identically zero. Its coefficients depend continuously
on $(K_1,\ldots,K_s)$ in the Hausdorff metric.
\end{proposition}

\begin{proof}
First consider $m$ centered segments. If $m<n$, their sum has
dimension less than $n$ and its moment matrix is zero.
If $m\ge n$, every generator matrix is a limit of matrices whose
$n$-column minors are all nonzero. Each minor is a nonzero
polynomial in the entries: its selected columns can be chosen
to form the identity matrix. The product of these finitely
many minors is again a nonzero polynomial, whose zero set
has empty interior, since a nonzero polynomial cannot vanish
on an open set. This proves the required density.
Lemmas~\ref{lem:tilemoment}
and~\ref{lem:continuity} give the polynomial assertion for every
segment list.

For centered zonotopes, expand each $K_i$ into centered segments
and set all segment parameters in its group equal to $\lambda_i$.
The resulting polynomial still has total degree $n+2$.

For zonoids, take centered zonotopes $K_i^{(j)}\to K_i$.
For $\lambda_i\ge0$,
\[
 d_H\left(\sum_i\lambda_iK_i^{(j)},\sum_i\lambda_iK_i\right)
 \le\sum_i\lambda_i d_H(K_i^{(j)},K_i)\longrightarrow0.
\]
Lemma~\ref{lem:continuity} therefore gives a polynomial limit.
Finally, its coefficients are fixed linear combinations of moment
matrices evaluated on the grid $\{1,\ldots,n+3\}^s$.
The interpolation weights depend only on $n$ and $s$.
The same inequality and Lemma~\ref{lem:continuity} show that
the grid evaluations vary continuously with the bodies,
which proves coefficient continuity.
\end{proof}

\section{The Gale formula and coefficient positivity}
\label{sec:gale}\label{sec:all}

In this section let $m=n+2$ and
$U=[u_1\ \cdots\ u_m]\in\R^{n\times m}$.
Define
\begin{equation}\label{eq:H}
 H_U=\coeff{t_1\cdots t_m}
   {\M\left(\sum_{i=1}^m[-t_iu_i,t_iu_i]\right)}.
\end{equation}
This is the fully mixed coefficient: it uses each segment
parameter exactly once. When $U$ has row rank $n$, its
kernel is two dimensional. A Gale matrix then has two
rows forming a basis of $\ker U$.
Its $i$th column records the coefficients of $u_i$ in
the two chosen linear dependences among the generators.
Changing the kernel basis multiplies the Gale matrix on
the left by an invertible $2\times2$ matrix.
In a complementary pair of minors, the column indices
retained in $G$ are precisely those deleted from $U$.

\begin{lemma}\label{lem:minors}
Suppose that $U$ has row rank $n$.
If the rows of $G\in\R^{2\times m}$ form a basis of $\ker U$,
and $g_i$ is its $i$th column, there is $\kappa>0$ such that
\begin{equation}\label{eq:minors}
 |\det U_{[m]\setminus\{p,q\}}|
       =\kappa|\det(g_p,g_q)|\qquad(p\ne q).
\end{equation}
\end{lemma}

\begin{proof}
After relabeling columns, write $U=D[\Id_n\ p\ q]$ with $D$
invertible. A basis matrix for its kernel is
\[
 G_0=\begin{pmatrix}-p^T&1&0\\-q^T&0&1\end{pmatrix}.
\]
For the two final columns, the absolute values of the complementary
minors of $U$ and $G_0$ are $|\det D|$ and one.
For one old and one final deleted column, the corresponding
minor has absolute value $|\det D|$
times $|p_i|$ or $|q_i|$ on the $U$ side, and the same latter
factor on the $G_0$ side. For two old deleted columns, the
absolute values are
$|\det D|\,|p_iq_j-p_jq_i|$ and $|p_iq_j-p_jq_i|$.
These exhaust the cases, including $n=1$, when the last case is
absent. Since $G=AG_0$ for an invertible $2\times2$ matrix $A$,
\eqref{eq:minors} follows with
$\kappa=|\det D|/|\det A|$.
\end{proof}

\begin{theorem}\label{thm:gale}
Suppose that all $n$-column minors of $U$ are nonzero.
After changing signs and ordering the generators, there is a basis
$a,b$ of $\ker U$ such that $b_i>0$ and the numbers
$\tau_i=a_i/b_i$ satisfy $\tau_1<\cdots<\tau_m$.
With $\kappa$ as in Lemma~\ref{lem:minors} for
$G=(a^T;b^T)$ and $S_k=\sum_{i=1}^k b_iu_i$, one has
\begin{equation}\label{eq:gale}
 H_U=2^{n+1}\kappa\sum_{k=1}^{m-1}
             (\tau_{k+1}-\tau_k)S_kS_k^T.
\end{equation}
In particular, $H_U$ is positive definite.
\end{theorem}

\begin{proof}
The kernel of $U$ has dimension two. For each coordinate $i$,
some kernel vector has nonzero $i$th coordinate: the other
$n+1$ columns span $\R^n$, so they can express $u_i$.
Thus each coordinate zero set is a proper subspace of $\ker U$.
Choose $b\in\ker U$ outside the union of these finitely many
subspaces. Replace $u_i$ by $\sgn(b_i)u_i$ and $b_i$ by
$|b_i|$. These changes leave the centered segments unchanged and give $Ub=0$
with $b_i>0$.
We continue to write $U$ for the matrix after these sign changes.

Take $a\in\ker U$ independent of $b$ and put
\[
 G=\begin{pmatrix}a^T\\b^T\end{pmatrix},\qquad
 g_i=\binom{a_i}{b_i},\qquad v_i=b_iu_i.
\]
All two-column minors of $G$ are nonzero by
Lemma~\ref{lem:minors}. Hence the $\tau_i=a_i/b_i$ are distinct,
and we may order the generators accordingly. A permutation
of the generators also relabels the parameters and leaves their squarefree
product, and hence $H_U$, unchanged. Moreover,
\begin{equation}\label{eq:distance}
 |\det U_{[m]\setminus\{p,q\}}|
       =\kappa b_pb_q|\tau_p-\tau_q|,
 \qquad \sum_i v_i=0.
\end{equation}

Since $G$ has row rank two, there is a height vector
$w$ satisfying $Gw=(1,0)^T$.
For $I^c=[m]\setminus I=\{p,q\}$, let $y_I$ and $r_{Ij}$ be as in
\eqref{eq:residual}. The full residual vector
$r_I=w-U^Ty_I$ is supported on $\{p,q\}$.
The identity $GU^T=0$ gives $Gr_I=Gw$, or
\[
 g_pr_{Ip}+g_qr_{Iq}=\binom10.
\]
Cramer's rule yields
\begin{equation}\label{eq:signs}
 r_{Ip}=\frac{b_q}{\det(g_p,g_q)},\qquad
 r_{Iq}=-\frac{b_p}{\det(g_p,g_q)}.
\end{equation}
Thus this common height vector satisfies every nonzero-residual
condition in Lemma~\ref{lem:tiling}, and
$\sgn(r_{Ip}r_{Iq})=-1$ for every $I$.

Fix $\xi\in\R^n$. The prefactor in the tile formula
\eqref{eq:tilemoment} already contains every $t_i$ with $i\in I$
once. To obtain $t_1\cdots t_m$, the remaining factor must
therefore supply $t_pt_q$, where $I^c=\{p,q\}$.
Only the cross term in $(\xi^Tc_I(t))^2$ does so; it has
coefficient $2\sgn(r_{Ip}r_{Iq})\ip{\xi}{u_p}\ip{\xi}{u_q}$.
The variance terms and the squares of individual center
terms repeat a variable and do not contribute.
Consequently,
\begin{align}
 \xi^TH_U\xi
 &=2^{n+1}\sum_{\substack{I\subset[m]\\|I|=n}}
    |\det U_I|\sgn(r_{Ip}r_{Iq})
      \ip{\xi}{u_p}\ip{\xi}{u_q}\notag\\
 &=-2^{n+1}\kappa\sum_{p<q}(\tau_q-\tau_p)
                  \ip{\xi}{v_p}\ip{\xi}{v_q}.
 \label{eq:distanceform}
\end{align}
Set $\Delta_k=\tau_{k+1}-\tau_k>0$, the consecutive gaps
between the ordered real numbers. The vector $S_k$ is the
prefix sum $v_1+\cdots+v_k$.
For $p<q$, write $\tau_q-\tau_p=\sum_{k=p}^{q-1}\Delta_k$.
We interchange these finite sums and separate the indices into
$p\le k$ and $q>k$. Their vector sums are $S_k$ and $-S_k$
because $\sum_i v_i=0$. Hence
\begin{align}
 -\sum_{p<q}(\tau_q-\tau_p)
       \ip{\xi}{v_p}\ip{\xi}{v_q}
 &=-\sum_{k=1}^{m-1}\Delta_k
       \ip{\xi}{S_k}\ip{\xi}{-S_k}\notag\\
 &=\sum_{k=1}^{m-1}\Delta_k\ip{\xi}{S_k}^2.
 \label{eq:prefix}
\end{align}
For every $\xi$, equations \eqref{eq:distanceform}
and \eqref{eq:prefix} give the quadratic form on the
right-hand side of \eqref{eq:gale}. Symmetric matrices
are determined by their quadratic forms, so \eqref{eq:gale} follows.

Finally, set $S_0=S_m=0$. The relations
$b_iu_i=S_i-S_{i-1}$ show that $S_1,\ldots,S_{m-1}$
span $\R^n$, since the columns of $U$ span $\R^n$.
For every nonzero $\xi$, at least one $\ip{\xi}{S_k}$
is nonzero. All weights in \eqref{eq:gale} are positive,
so $\xi^TH_U\xi>0$.
\end{proof}

\begin{corollary}\label{cor:squarefree}
For every list $u_1,\ldots,u_{n+2}\in\R^n$, without a genericity
assumption, the matrix $H_U$ defined in \eqref{eq:H} is positive
semidefinite.
\end{corollary}

\begin{proof}
Approximate $U$ by matrices with all $n$-column minors nonzero.
Their coefficients converge by Proposition~\ref{prop:polynomiality}.
For each $\xi$, the corresponding quadratic forms converge
and are nonnegative by Theorem~\ref{thm:gale}. Their limit
$\xi^TH_U\xi$ is therefore nonnegative as well.
\end{proof}

\begin{proof}[Proof of Theorem~\ref{thm:main}]
Polynomiality follows from Proposition~\ref{prop:polynomiality}.
Uniqueness follows because two polynomials that agree on
the positive orthant, an open set, have the same coefficients.
First take an arbitrary finite list of centered segments
$I_1,\ldots,I_M$ and write
\begin{equation}\label{eq:segmentpoly}
 f(t)=\M\left(\sum_{i=1}^M t_iI_i\right)
       =\sum_{|\alpha|=N}A_\alpha t^\alpha,\qquad N=n+2.
\end{equation}
Fix $\alpha$ with $|\alpha|=N$. Replace $I_i$ by
$\alpha_i$ identical copies and omit indices with $\alpha_i=0$.
The resulting list contains exactly $N$ segments.
For nonnegative parameters, Minkowski addition gives
$\sum_j s_{ij}I_i=(\sum_j s_{ij})I_i$.
Thus its moment polynomial is obtained from
\eqref{eq:segmentpoly}
by the substitutions
\begin{equation}\label{eq:copy}
 t_i=\sum_{j=1}^{\alpha_i}s_{ij},
\end{equation}
with omitted parameters set to zero.
To contribute the product of all $N$ new variables, a monomial
of \eqref{eq:segmentpoly} must have total degree $\alpha_i$
in the $i$th group. Thus only $t^\alpha$ contributes.
For $\alpha_i>0$, the product of all $\alpha_i$ variables
in the expansion of
$(s_{i1}+\cdots+s_{i\alpha_i})^{\alpha_i}$ occurs
$\alpha_i!$ times, one for each ordering of the factors.
The resulting squarefree
coefficient is therefore
\begin{equation}\label{eq:factorial}
 \left(\prod_{i=1}^M\alpha_i!\right)A_\alpha.
\end{equation}
Here $0!=1$, in agreement with omitting a group having no copies.
Corollary~\ref{cor:squarefree} makes this matrix positive
semidefinite. The factorial factor is positive, so
$A_\alpha\succeq0$.

For centered zonotopes $K_1,\ldots,K_s$, expand each $K_i$
into finitely many centered segments. Set the parameters in
the $i$th group equal to $\lambda_i$. Every matrix coefficient
is then a sum of positive semidefinite coefficients from
\eqref{eq:segmentpoly}.
For general origin-symmetric zonoids, take centered zonotope
approximations to each $K_i$.
Proposition~\ref{prop:polynomiality} gives coefficientwise
convergence in the fixed $s$ variables. The positive semidefinite
cone is closed.
This completes the proof of Theorem~\ref{thm:main}.
\end{proof}

\begin{remark}
The number $n+2$ in the coefficient reduction is essential to
the present argument. It makes the Gale space two dimensional,
and the complementary minors become weighted distances on a
line. For a radial moment of order $2q$, the analogous
squarefree reduction uses $n+2q$ segments and, for a full-rank
generator list, a Gale space of dimension $2q$.
Formula~\eqref{eq:prefix} supplies the
positivity needed for quadratic moments.
\end{remark}

\section{Quadratically weighted surface area}\label{sec:surface}

We first prove the analytic inequality behind Theorem~\ref{thm:surface}.
In Question~5.3 of \cite{FLMZ}, the authors ask for the inequality
\eqref{eq:boundary} with factor \(2/d\), where \(d=n-1\ge2\) and
\(D\) is a compact convex subset of the support of \(h\). Their one-dimensional
inequality, for which they credit Fedor Nazarov with a proof, yields
the factor \(2\) in every dimension.

\begin{proposition}\label{prop:boundary}
Let \(d\geq1\), let \(D\subset\R^d\) be a convex body, and let
\(h:\R^d\to[0,\infty)\) be a finite convex function. Then
\begin{equation}\label{eq:boundary}
  \int_{\partial D} \bigl(|x|^2+h(x)^2\bigr)\,d\HH^{d-1}(x)
  \ \geq\ 2\int_D h(x)\sqrt{1+|\nabla h(x)|^2}\,dx .
\end{equation}
The constant \(2\) is optimal in every dimension.
\end{proposition}

\begin{proof}
The inequality for \(d=1\) is (35) of \cite{FLMZ}.
Fix \(d\geq2\) and a unit vector \(u\). For
\(y\in u^\perp\), write a nondegenerate chord of \(D\) as
\(\{y+ru:\alpha\leq r\leq\beta\}\). Apply the one-dimensional inequality
to \(g(r)=h(y+ru)\). It gives
\[
 \alpha^2+\beta^2+g(\alpha)^2+g(\beta)^2
 \ \geq\ 2\int_\alpha^\beta g(r)\sqrt{1+g'(r)^2}\,dr .
\]
Integrate over \(y\) in the orthogonal projection of \(D\) onto
\(u^\perp\). The endpoints are counted by the area formula for the
projection of \(\partial D\), whose tangential Jacobian is
\(|\nu(x)\cdot u|\), where \(\nu(x)\) is the outer unit normal.
Since \(r=x\cdot u\) on each chord, this yields
\[
 \int_{\partial D}\bigl((x\cdot u)^2+h(x)^2\bigr)|\nu(x)\cdot u|\,
       d\HH^{d-1}(x)
 \ \geq\ 2\int_D h(x)\sqrt{1+(\nabla h(x)\cdot u)^2}\,dx .
\]
The restriction of \(h\) to a neighborhood of \(D\) is Lipschitz, so
the derivatives on almost every chord agree almost everywhere with the
directional derivatives in this formula.

Now take \(u\) uniformly distributed on the unit sphere. By rotation
invariance, \(c_d=\mathbb E|e\cdot u|>0\) is independent of the unit
vector \(e\). Since \((x\cdot u)^2\le |x|^2\), the averaged left-hand
side is at most \(c_d\) times the left-hand side of
\eqref{eq:boundary}. If \(p\ne0\), then
\[
 \sqrt{1+(p\cdot u)^2}
 \ \geq\ \left|\frac{p}{|p|}\cdot u\right|\sqrt{1+|p|^2}.
\]
It follows that \(\mathbb E\sqrt{1+(p\cdot u)^2}\geq
c_d\sqrt{1+|p|^2}\), also for \(p=0\). Taking \(p=\nabla h(x)\)
and dividing by \(c_d\) proves \eqref{eq:boundary}.

To see sharpness for \(d\geq2\), take \(D=[0,1]\times[-R,R]^{d-1}\) and
\(h(x)=b\max\{x_1,0\}\). With \(R\) fixed, the ratio of the boundary
integral to \(\int_D h\sqrt{1+|\nabla h|^2}\) tends to
\(2+2(d-1)/(3R)\) as \(b\to\infty\).
Indeed, after division by \(b^2\), the face \(x_1=1\) contributes
\((2R)^{d-1}\) and the lateral faces contribute
\(2(d-1)(2R)^{d-2}/3\), while the denominator tends after the same
scaling to \((2R)^{d-1}/2\). Let \(R\to\infty\). In dimension one
the same example on \([0,1]\) gives the limit \(2\).
\end{proof}

If \(D\) is compact and convex with empty interior, the integral over
\(D\) on the right of \eqref{eq:boundary} is zero. Thus the inequality
also covers the lower-dimensional sets allowed in Question~5.3.

To prove the surface-area comparison, we first add a single segment.
For a polytope, the change in weighted surface area can be read from
the upper boundary in the direction of the segment.

\begin{proof}[Proof of Theorem~\ref{thm:surface}]
First suppose that \(K\) is a polytope and the summand is a segment
with one endpoint at the origin. By rotation and rescaling its length,
write the sum as \(K+[0,t e_n]\). Let \(D\subset\R^{n-1}\) be the
orthogonal projection of \(K\), and let \(f(y)\) be the upper endpoint
of its vertical fiber over \(y\). Adding the segment raises the upper
graph to \(f+t\) and leaves the lower graph fixed. Over \(\partial D\)
the vertical sides acquire the strip between heights \(f\) and \(f+t\).
Thus, with \(dS=d\HH^{n-2}\) on \(\partial D\),
\begin{align*}
 \frac{d}{dt}P_2(K+[0,t e_n])
   ={}&\int_{\partial D}\bigl(|y|^2+(f(y)+t)^2\bigr)\,dS(y)\\
     &+2\int_D (f(y)+t)\sqrt{1+|\nabla f(y)|^2}\,dy .
\end{align*}
This identity follows by integrating separately on the upper graph
and on the vertical strips. Edges between facets have zero surface area.
The function \(f\) is a minimum of finitely many affine functions on
\(D\), so \(h=\max\{-f-t,0\}\) extends to a nonnegative convex
function on \(\R^{n-1}\). We have \((f+t)^2\geq h^2\) on \(\partial D\).
In the interior the negative part of the second integrand is
\(2h\sqrt{1+|\nabla h|^2}\) almost everywhere. Proposition~\ref{prop:boundary}
therefore gives a nonnegative derivative for every \(t\geq0\).

To pass to general convex bodies, observe that
\(F_{1,K}(r)=\tr\M(K+rB^n)\) is a polynomial of degree at most
\(n+2\) by \cite[Corollary~2]{AleskerIntegrals}. Its coefficient
of \(r\) is \(P_2(K)\) by the weighted first-variation formula for
the Euclidean ball~\cite{FLMZ}. If \(K_j\to K\) in the Hausdorff
metric, Lemma~\ref{lem:continuity} gives
\(F_{1,K_j}(r)\to F_{1,K}(r)\) for every \(r\ge0\) and hence
convergence of their coefficients. In particular, \(P_2(K_j)\to P_2(K)\). Polytope approximation now proves the segment
case for every convex body \(K\).

Every zonotope containing the origin can be written as a sum of
segments with one endpoint at the origin. Indeed, write the zonotope
as a sum of segments \(I_1+\cdots+I_m\), absorbing any translation
into \(I_1\). Since the sum contains zero, choose \(a_i\in I_i\)
with \(\sum_i a_i=0\). Replacing \(I_i\) by \(I_i-a_i\) preserves
the sum. Each resulting segment contains zero and is the Minkowski
sum of the two segments from zero to its endpoints. Iterating the segment case proves the assertion for such
zonotopes. Finally, approximate \(L\) by zonotopes \(L_i\).
If \(a_i\in L_i\) is closest to the origin, then \(a_i\to0\), so
\(L_i-a_i\to L\) also. Continuity of \(P_2\) completes the proof.
\end{proof}

\section*{Declaration of generative AI use}

During the preparation of this work, the author(s) used artificial intelligence (AI) for 
the literature searches, improving the language and readability of the manuscript.

\end{document}